\documentclass[11pt]{article}
\usepackage{mathrsfs}
\usepackage{amsmath}
\usepackage{amsthm}
\usepackage{amssymb}
\usepackage{amsfonts}
\usepackage{xcolor}
\usepackage{graphicx}
\usepackage{geometry}
\usepackage{manfnt}
\usepackage[pagewise]{lineno}
\usepackage[colorlinks,linkcolor=blue,citecolor=blue,urlcolor=blue]{hyperref}
\usepackage{caption}
\newtheorem{theorem}{Theorem}[section]

\newtheorem{lemma}[theorem]{Lemma}

\newtheorem{remark}[theorem]{Remark}

\numberwithin{equation}{section}

\def\geq{\geqslant}
\begin{document}
\title{\bfseries A note on the Euler--Maruyama scheme for SDEs with low-regularity drift}
\author{Jinlong Wei$^a$, Junhao Hu$^b$, Guangying Lv$^c$ and Chenggui Yuan$^d$\thanks{Corresponding author: C.Yuan@swansea.ac.uk.}
\\{\small \it $^a$School of Statistics and Mathematics, Zhongnan University of Economics}\\
{\small \it  and Law, Wuhan 430073, China}  
\\ {\small \it $^b$School of Mathematics and Statistics, South-Central Minzu University} \\ {\small \it Wuhan 430074, China} 
\\ {\small \it $^c$College of Mathematics and Statistics,
Nanjing University of Information}
\\{\small \it  Science and Technology, Nanjing 210044, China}
\\ {\small \it $^d$Department of Mathematics, Swansea University, Bay Campus} \\ {\small \it Swansea SA1 8EN, United Kingdom} 
}
\date{}
\maketitle
\noindent\rule{\linewidth}{0.4pt}
\vskip1mm\noindent\textbf{Abstract} We study the strong convergence of the polygonal Euler--Maruyama scheme for SDEs with additive Brownian noise and drift in the Lebesgue--H\"older space $L^q([0,T];\mathcal C_b^\alpha(\mathbb R^d;\mathbb R^d))$, where $0<\alpha<1$ and $2/(1+\alpha)<q<2$. By combining meshwise conditional expectations, martingale cancellation and stochastic sewing, we establish, for every $p\in[2,\infty)$, the strong $L^p$-convergence rate $(3+\alpha)/2-2/q$ in the supremum norm and $(3+\alpha)/2-2/q-\gamma$ in a weighted H\"older topology, for $0\le\gamma<(1+\alpha)/2-1/q$.

\vskip2mm\noindent\textbf{Keywords:} Euler--Maruyama scheme; Low-regularity drift; Strong convergence; Stochastic sewing

\vskip2mm\noindent\textbf{MSC (2020):} 65C30; 60H50
\vskip0mm\noindent\rule{\linewidth}{0.4pt}

\section{Introduction and main result}\label{sec1}\setcounter{equation}{0}
Let $T>0$ and let $B$ be a $d$-dimensional standard Brownian motion on a filtered probability space $(\Omega,\mathcal F,\{\mathcal F_t\}_{t\in[0,T]},\mathbb P)$ satisfying the usual conditions. Consider the stochastic differential equation
\begin{equation}\label{1.1}
 X_t=x+\int_0^t b(r,X_r)dr+B_t,\qquad t\in[0,T],
\end{equation}
where $x\in\mathbb R^d$ and the Borel measurable drift satisfies
\begin{equation}\label{1.2}
 b\in L^q([0,T];\mathcal C_b^\alpha(\mathbb R^d;\mathbb R^d)),\qquad
 0<\alpha<1,\qquad \tfrac{2}{1+\alpha}<q<2.
\end{equation}
The subcritical condition in \eqref{1.2} ensures strong well-posedness of \eqref{1.1}; see, for example, \cite{GG,WHY}.

\smallskip
For $n\in\mathbb N$, write $h=T/n$, $t_k=kh$, and $\kappa_n(t)=h\lfloor t/h\rfloor$. We study the polygonal Euler--Maruyama scheme
\begin{equation}\label{1.3}
 X_t^n=x+\int_0^t b(r,X^n_{\kappa_n(r)})dr+B_t.
\end{equation}
Unlike the classical Euler--Maruyama scheme, \eqref{1.3} discretizes only the spatial argument of the drift. At the mesh points it uses the time integrals of $b$ over the mesh cells, and is therefore invariant under changes to the drift on time-null sets.

\smallskip
The strong convergence of Euler approximations for SDEs
with irregular drifts has attracted considerable attention;
see, for example, \cite{DG,LS,MY,NS,NT}.
For autonomous drifts with spatial H\"older regularity
of order $\alpha$, Butkovsky, Dareiotis and
Gerencs\'er~\cite{BDG1} established, in the Brownian case,
every convergence rate strictly below $(1+\alpha)/2$
by means of the stochastic sewing lemma of L\^e~\cite{Le20}.
We also refer to \cite{DGL} for related results
under Sobolev regularity assumptions.

\smallskip
When the drift is time-dependent, its temporal regularity
or integrability becomes an additional factor in determining
the convergence rate.
Strong approximation results under spatial and temporal
regularity assumptions can be found in \cite{BHY,Pamen,NT1}.
For drifts that are merely integrable in time and space,
density and strong convergence estimates have been obtained
in \cite{JS,LL} under the Krylov--R\"ockner condition
$2/q+d/\rho<1$ for
$b\in L^q([0,T];L^\rho(\mathbb R^d;\mathbb R^d))$,
which necessarily requires $q>2$.
By contrast, positive spatial H\"older regularity allows
the temporal integrability exponent to fall below two,
as in \eqref{1.2}.
In this regime, however, the lack of square integrability
in time may prevent the use of the usual Girsanov argument,
and a more delicate analysis of the approximation error
is required.

\smallskip
The purpose of this note is to obtain refined strong
convergence rates in the regime $2/(1+\alpha)<q<2$.
Our approach exploits the fact that the increments of the
finite-variation part of $X^n$ within each mesh cell are
measurable with respect to the filtration at its left endpoint.
This observation allows us to separate the corresponding
error into a conditional mean and a centered fluctuation,
which are controlled by heat-semigroup smoothing and
martingale cancellation, respectively.
Combining this meshwise analysis with stochastic sewing
estimates for the remaining error terms, we obtain
strong convergence rates in both the supremum norm
and a weighted H\"older topology.

\smallskip
To state our main result, for $0\le s\le t\le T$, set
\[
w_{b,\alpha,q}(s,t)
=\int_s^t
\|b(r,\cdot)\|_{\mathcal C_b^\alpha(\mathbb R^d;\mathbb R^d)}^q
dr.
\]
For $\gamma\in[0,1)$ and a continuous function
$f:[0,T]\to\mathbb R^d$, define
\[
\begin{split}
\|f\|_{\mathcal C_{[0,T]}^{\gamma,w_{b,\alpha,q}^{1/q}}
(\mathbb R^d)}
:=\sup_{t\in[0,T]}|f_t|+\sup_{0\le s<t\le T}
\frac{|f_t-f_s|}
{(t-s)^\gamma w_{b,\alpha,q}(s,t)^{1/q}}.
\end{split}
\]
Here and below, $0/0$ is understood to be zero, while a positive numerator divided by zero is understood to be $+\infty$.

\smallskip
We are now in a position to state our main result.
\begin{theorem}\label{the1.1}
Let $X$ and $X^n$ be given by \eqref{1.1} and
\eqref{1.3}, respectively, and assume \eqref{1.2}.
Then, for every $p\in[2,\infty)$ and
$\gamma\in[0,(1+\alpha)/2-1/q)$, there exists a
positive constant $C$, depending only on
$d,T,\alpha,q,p,\gamma$ and
$\|b\|_{L^q([0,T];\mathcal C_b^\alpha
(\mathbb R^d;\mathbb R^d))}$, such that
\begin{equation}\label{1.4}
\|X-X^n\|_{L^p(\Omega;
\mathcal C_{[0,T]}^{\gamma,w_{b,\alpha,q}^{1/q}}
(\mathbb R^d))}
\le
Cn^{-\frac{3+\alpha}{2}+\frac2q+\gamma}.
\end{equation}
In particular, taking $\gamma=0$ in \eqref{1.4}, we have
\begin{equation}\label{1.5}
\|X-X^n\|_{L^p(\Omega;\mathcal C([0,T];\mathbb R^d))}
\le
Cn^{-\frac{3+\alpha}{2}+\frac2q}.
\end{equation}
\end{theorem}

\begin{figure}[htbp]
\centering
\includegraphics[width=0.6\linewidth]{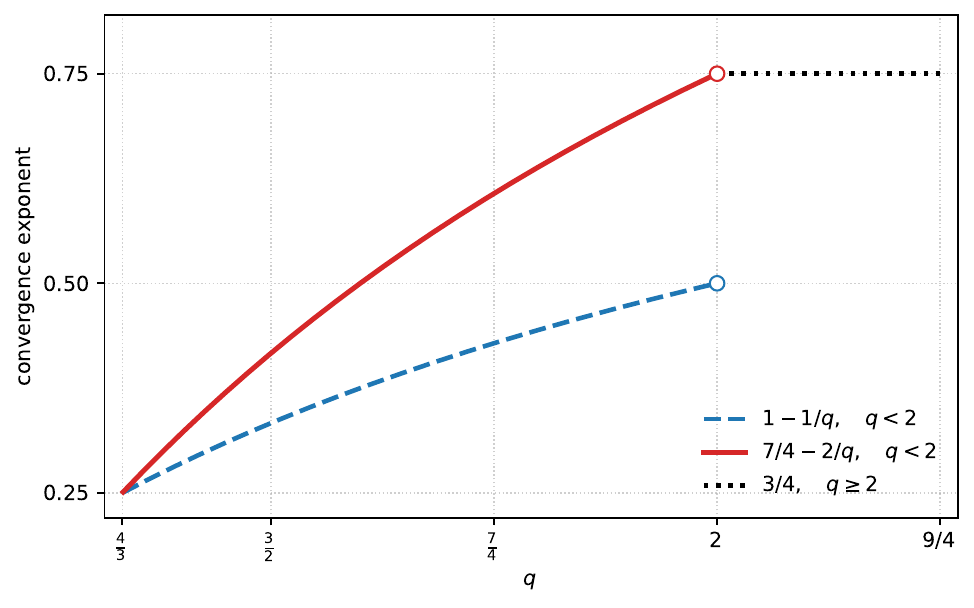}

\makeatletter
\let\oldmakecaption\@makecaption
\renewcommand{\@makecaption}[2]{%
    \footnotesize\oldmakecaption{#1}{#2}}
\makeatother

\caption{Comparison of strong convergence exponents
for $\alpha=1/2$.
The blue dashed and red solid curves represent the rates
$1-1/q$ and $7/4-2/q$, respectively, for $4/3<q<2$.
The black dotted line represents the supremum of the
established rates for $q\ge2$.}
\label{fig:rates}
\end{figure}

\begin{remark}\label{rem1.2}
In the subcritical Lebesgue--H\"older regime given by \eqref{1.2}, Wei, Hu,
Lv and Yuan~\cite{WHLY} established strong convergence
of the polygonal Euler--Maruyama scheme with every rate
strictly below $(1+\alpha)/2$ when $q\in[2,\infty]$,
and with rate $1-1/q$ when $q\in(2/(1+\alpha),2)$. Under the same assumptions on the drift, estimate~\eqref{1.5}
improves the latter rate by precisely $(1+\alpha)/2-1/q>0$,
while, for $\gamma>0$, \eqref{1.4} improves the rate in the weighted
H\"older topology by $(1+\alpha)/2-1/q-\gamma>0$. Moreover, $(3+\alpha)/2-2/q\rightarrow
(1+\alpha)/2$ as $q\uparrow2$.
Thus, the improved convergence exponent matches, in the
limit as $q\uparrow2$, the supremum of the established
rates in the regime $q\ge2$,
as illustrated in Figure~\ref{fig:rates}.
\end{remark}

\section{A meshwise error estimate}\label{sec2}\setcounter{equation}{0}
Throughout the proof, $C$ denotes a positive constant independent of
$n$ and of the time intervals under consideration, whose value may
change from line to line. For simplicity, write
$w(s,t)=w_{b,\alpha,q}(s,t)$, $\varphi_t=X_t-B_t$ and
$\varphi_t^n=X_t^n-B_t$.

\begin{lemma}\label{lem2.1}
Assume \eqref{1.2} and set
\[
\mathcal J_t=\int_0^t
\big[b(r,B_r+\varphi_r^n)
-b(r,B_r+\varphi_{\kappa_n(r)}^n)\big]dr.
\]
Then for every $p\in[2,\infty)$ and $0\le s<t\le T$,
\begin{equation}\label{2.1}
\|\mathcal J_t-\mathcal J_s\|_{L^p(\Omega;\mathbb R^d)}
\le C h^{\frac{3+\alpha}{2}-\frac2q}w(s,t)^{\frac1q}.
\end{equation}
Moreover, for every $\gamma\in[0,(1+\alpha)/2-1/q)$,
\begin{equation}\label{2.2}
\|\mathcal J\|_{L^p(\Omega;
\mathcal C_{[0,T]}^{\gamma,w^{1/q}}(\mathbb R^d))}
\le C h^{\frac{3+\alpha}{2}-\frac2q-\gamma}.
\end{equation}
In particular, taking $\gamma=0$ in \eqref{2.2}, we have
\[
\|\mathcal J\|_{L^p(\Omega;\mathcal C([0,T];\mathbb R^d))}
\le C h^{\frac{3+\alpha}{2}-\frac2q}.
\]
\end{lemma}

\begin{proof}
Let $\{P_t\}_{t\ge0}$ be the heat semigroup associated with $B$,
and let $\mathbb E^s$ denote the conditional expectation given
$\mathcal F_s$. For
$f\in\mathcal C_b^\alpha(\mathbb R^d;\mathbb R^d)$
and $t>0$, we have
\begin{equation}\label{2.3}
\begin{cases}
\|\nabla^iP_tf\|_\infty
\le C\|f\|_{\mathcal C_b^\alpha(\mathbb R^d;\mathbb R^d)}
t^{\frac{\alpha-i}{2}},\quad i=1,2,\\[1mm]
\|\partial_t\nabla^iP_tf\|_\infty
\le C\|f\|_{\mathcal C_b^\alpha(\mathbb R^d;\mathbb R^d)}
t^{\frac{\alpha-i-2}{2}},\quad i=0,1.
\end{cases}
\end{equation}

\smallskip
For $t_k\le r<t_{k+1}$, by \eqref{1.3} and
H\"older's inequality, we have
\begin{equation}\label{2.4}
\begin{split}
|\varphi_r^n-\varphi_{t_k}^n|
=\left|\int_{t_k}^r b(u,X_{t_k}^n)du\right|
\le w(t_k,t_{k+1})^{\frac1q}(r-t_k)^{1-\frac1q}.
\end{split}
\end{equation}
Set
\[
F_r=b(r,B_r+\varphi_r^n)
-b(r,B_r+\varphi_{\kappa_n(r)}^n),
\qquad G_r=\mathbb E^{\kappa_n(r)}F_r.
\]
Note that both $\varphi_{t_k}^n$ and
$\varphi_r^n-\varphi_{t_k}^n$ are
$\mathcal F_{t_k}$-measurable for $t_k\le r<t_{k+1}$.
This, together with the independence of $B_r-B_{t_k}$
from $\mathcal F_{t_k}$, yields
\[
\begin{split}
G_r
=P_{r-t_k}b(r,\cdot)(B_{t_k}+\varphi_r^n)
-P_{r-t_k}b(r,\cdot)(X_{t_k}^n),
\qquad t_k<r<t_{k+1}.
\end{split}
\]
By the mean-value inequality, \eqref{2.3} and \eqref{2.4},
we obtain
\begin{equation}\label{2.5}
|G_r|
\le C\|b(r,\cdot)\|_{\mathcal C_b^\alpha
(\mathbb R^d;\mathbb R^d)}
w(t_k,t_{k+1})^{\frac1q}
(r-t_k)^{\frac{1+\alpha}{2}-\frac1q}.
\end{equation}
On the other hand, the spatial H\"older continuity of $b$
and \eqref{2.4} yield
\begin{equation}\label{2.6}
|F_r|
\le C\|b(r,\cdot)\|_{\mathcal C_b^\alpha
(\mathbb R^d;\mathbb R^d)}
w(t_k,t_{k+1})^{\frac\alpha q}
(r-t_k)^{\alpha(1-\frac1q)}.
\end{equation}

\smallskip
Write $\mathcal J_t=A_t+Z_t$, where
\[
A_t=\int_0^tG_rdr,\qquad
Z_t=\int_0^t(F_r-G_r)dr.
\]
For fixed $0\le s<t\le T$ and $k=0,\ldots,n-1$, set $I_k=[s,t]\cap[t_k,t_{k+1}]$ and
$Y_k=\int_{I_k}F_rdr$.
For an interval $I=[a,b]\subset[0,T]$, write $w(I)=w(a,b)$,
with $w(\emptyset)=0$. By conditional Fubini,
$\mathbb E^{t_k}Y_k=\int_{I_k}G_rdr$.
It follows from \eqref{2.5}, \eqref{2.6} and
H\"older's inequality that
\[
|\mathbb E^{t_k}Y_k|
\le C h^{\frac{1+\alpha}{2}-\frac1q}
|I_k|^{1-\frac1q}
w(I_k)^{\frac1q}w(t_k,t_{k+1})^{\frac1q}
\]
and
\[
|Y_k|
\le C h^{\alpha(1-\frac1q)}
|I_k|^{1-\frac1q}
w(I_k)^{\frac1q}w(t_k,t_{k+1})^{\frac\alpha q}.
\]
Since $2/q>1$,
\[
\sum_{k=0}^{n-1}w(I_k)=w(s,t),\qquad
\sum_{k=0}^{n-1}w(t_k,t_{k+1})=w(0,T),
\]
and $|I_k|\le \min\{h,\, t-s\}=:h\wedge(t-s)$, the Cauchy--Schwarz inequality
yields
\begin{equation}\label{2.7}
\begin{split}
|A_t-A_s|\le\sum_{k=0}^{n-1}|\mathbb E^{t_k}Y_k|
&\le C h^{\frac{1+\alpha}{2}-\frac1q}
(h\wedge(t-s))^{1-\frac1q}
\left(\sum_{k=0}^{n-1}w(I_k)^{\frac2q}\right)^{\frac12}
\left(\sum_{k=0}^{n-1}
w(t_k,t_{k+1})^{\frac2q}\right)^{\frac12}\\
&\le C h^{\frac{1+\alpha}{2}-\frac1q}
(h\wedge(t-s))^{1-\frac1q}w(s,t)^{\frac1q},
\end{split}
\end{equation}
where the last inequality follows from the superadditivity
of the control $w$.

\smallskip
On the other hand, since $Y_k$ is $\mathcal F_{t_{k+1}}$-measurable,
the sequence $\{Y_k-\mathbb E^{t_k}Y_k\}_{k=0}^{n-1}$
is a martingale-difference sequence with respect to the mesh
filtration. By the discrete Burkholder inequality,
\begin{equation}\label{2.8}
\begin{split}
\|Z_t-Z_s\|_{L^p(\Omega;\mathbb R^d)}
&\le C
\left(\sum_{k=0}^{n-1}
\|Y_k-\mathbb E^{t_k}Y_k\|_{L^p(\Omega;\mathbb R^d)}^2
\right)^{\frac12}\\
&\le C h^{\alpha(1-\frac1q)}
(h\wedge(t-s))^{1-\frac1q}
\left(\sum_{k=0}^{n-1}
w(I_k)^{\frac2q}w(t_k,t_{k+1})^{\frac{2\alpha}{q}}
\right)^{\frac12}\\
&\le C h^{\alpha(1-\frac1q)}
(h\wedge(t-s))^{1-\frac1q}w(s,t)^{\frac1q}.
\end{split}
\end{equation}
Combining \eqref{2.7} and \eqref{2.8} with
$h\wedge(t-s)\le h$ and
\begin{equation}\label{2.9}
(1+\alpha)\left(1-\tfrac1q\right)
-\left(\tfrac{3+\alpha}{2}-\tfrac2q\right)
=(1-\alpha)\left(\tfrac1q-\tfrac12\right)>0,
\end{equation}
we obtain \eqref{2.1}.

\smallskip
To prove \eqref{2.2}, note that $\gamma<1-1/q$.
It follows from \eqref{2.7} that, almost surely,
\begin{equation}\label{2.10}
|A_t-A_s|
\le C h^{\frac{3+\alpha}{2}-\frac2q-\gamma}
(t-s)^\gamma w(s,t)^{\frac1q}.
\end{equation}
For the estimate of $Z$, choose
\[
\gamma<\eta<
\min\left\{
\tfrac{1+\alpha}{2}-\tfrac1q,\,
\gamma+(1-\alpha)\left(\tfrac1q-\tfrac12\right)
\right\}.
\]
By \eqref{2.8}, \eqref{2.9} and
\[
(h\wedge(t-s))^{1-\frac1q}
\le h^{1-\frac1q-\eta}(t-s)^\eta,
\]
we have, for every $m\in[2,\infty)$,
\[
\begin{split}
\|Z_t-Z_s\|_{L^m(\Omega;\mathbb R^d)}
\le C h^{(1+\alpha)(1-\frac1q)-\eta}
(t-s)^\eta w(s,t)^{\frac1q}\le C h^{\frac{3+\alpha}{2}-\frac2q-\gamma}
(t-s)^\eta w(s,t)^{\frac1q}.
\end{split}
\]
Taking $m\ge p$ sufficiently large such that
$\eta-\gamma>1/m$, and applying the weighted
Kolmogorov--Chentsov theorem \cite[Lemma 2.6]{WHLY},
we obtain for $\gamma>0$
\begin{equation}\label{2.11}
\left\|\sup_{0\le s <t\le T}\frac{|Z_t-Z_s|}{(t-s)^\gamma w(s,t)^{1/q}}\right\|_{L^p(\Omega)}
\le C h^{\frac{3+\alpha}{2}-\frac2q-\gamma}.
\end{equation}

For $\gamma=0$, choose
\[
0<\eta<
\min\left\{
\tfrac{1+\alpha}{2}-\tfrac1q,\,
(1-\alpha)\left(\tfrac1q-\tfrac12\right)
\right\}.
\]
Similar calculations also yields that
\[
\|Z_t-Z_s\|_{L^m(\Omega;\mathbb R^d)}
\le Ch^{\frac{3+\alpha}{2}-\frac2q}
(t-s)^\eta w(s,t)^{\frac1q}, \quad \forall \ m \in 2,\infty)
\]
Choose $m\ge p$ with $1/m<\eta$. Applying the weighted
Kolmogorov--Chentsov theorem with $\gamma'\in(0,\eta-1/m)$, we obtain
\[
\left\|
\sup_{0\le s<t\le T}
\frac{|Z_t-Z_s|}
{(t-s)^{\gamma'}w(s,t)^{\frac1q}}
\right\|_{L^p(\Omega)}
\le Ch^{\frac{3+\alpha}{2}-\frac2q}.
\]
Consequently,
\[
\begin{split}
\left\|
\sup_{0\le s<t\le T}
\frac{|Z_t-Z_s|}{w(s,t)^{\frac1q}}
\right\|_{L^p(\Omega)}\le T^{\gamma'}
\left\|
\sup_{0\le s<t\le T}
\frac{|Z_t-Z_s|}
{(t-s)^{\gamma'}w(s,t)^{\frac1q}}
\right\|_{L^p(\Omega)}\le Ch^{\frac{3+\alpha}{2}-\frac2q}.
\end{split}
\]
Thus, \eqref{2.11} also holds for $\gamma=0$.
Since $A_0=Z_0=0$, combining \eqref{2.10}
and \eqref{2.11} yields \eqref{2.2} for every
$\gamma\in[0,(1+\alpha)/2-1/q)$.
\end{proof}

For later use, we recall from \cite[Lemma 2.5]{WHLY}
that, under \eqref{1.2}, for $g\in\{\varphi,\varphi^n\}$
and every $0\le s<t\le T$,
\begin{equation}\label{2.12}
\mathbb E^s|g_t-\mathbb E^sg_t|
\le Cw(s,t)^{\frac1q}
(t-s)^{1+\frac\alpha2-\frac1q},
\end{equation}
where $C$ depends only on $d,\alpha,q,T$ and
$\|b\|_{L^q([0,T];\mathcal C_b^\alpha
(\mathbb R^d;\mathbb R^d))}$.

\section{Proof of Theorem~\ref{the1.1}}\label{sec3}\setcounter{equation}{0}
By \eqref{1.1} and \eqref{1.3},
\begin{equation}\label{3.1}
\begin{split}
X_t-X_t^n
&=\int_0^t[b(r,B_r+\varphi_r)-b(r,B_r+\varphi_r^n)]dr+\mathcal J_t\\
&\quad+\int_0^t[b(r,B_r+\varphi_{\kappa_n(r)}^n)-b(r,B_{\kappa_n(r)}+\varphi_{\kappa_n(r)}^n)]dr=: \mathcal I_t+\mathcal J_t+\mathcal K_t,
\end{split}
\end{equation}
where $\mathcal J$ has been estimated in Lemma~\ref{lem2.1}. We next estimate $\mathcal I$ and $\mathcal K$ by stochastic sewing.

\smallskip
We recall the following form of the shifted stochastic
sewing lemma from \cite[Lemma 2.3]{WHLY}. Let $[S_0,T_0]\subset[0,T]$, $s_-=2s-t\geq S_0$, and $u=(s+t)/2$. Suppose that $Q_{s,t}$ is $\mathcal F_t$-measurable and, for some $\varepsilon_1,\varepsilon_2>0$,
\[
\|Q_{s,t}\|_{L^p(\Omega;\mathbb R^d)}\le C_1 w(s_-,t)^{\frac1q}(t-s)^{\varepsilon_1}, \quad
\|\mathbb E^{s_-}\delta Q_{s,u,t}\|_{L^p(\Omega;\mathbb R^d)}\le C_2 w(s_-,t)^{\frac2q}(t-s)^{\varepsilon_2},
\]
where $\delta Q_{s,u,t}=Q_{s,t}-Q_{s,u}-Q_{u,t}$. If $V$ is adapted and the sums of $Q$ along uniform partitions of $[s,t]$, omitting the first subinterval, converge in $L^1(\Omega;\mathbb R^d)$ to $V_t-V_s$, then
\begin{equation}\label{3.2}
\|V_t-V_s\|_{L^p(\Omega;\mathbb R^d)}\le C\big[C_1 w(s,t)^{\frac1q}(t-s)^{\varepsilon_1}+C_2 w(s,t)^{\frac2q}(t-s)^{\varepsilon_2}\big].
\end{equation}
Here $w^{2/q}$ is a control since $2/q>1$; in the notation
of the cited lemma, take $w_1=w_2=w^{2/q}$.

\medskip
\textbf{Step 1: Estimate of $\mathcal I$.}
Write $e=X-X^n=\varphi-\varphi^n$ and, for
$U=[S_0,T_0]\subset[0,T]$, set
\[
[e]_{w;U,p}
=\sup_{S_0\le s<t\le T_0}
\frac{\|e_t-e_s\|_{L^p(\Omega;\mathbb R^d)}}
{w(s,t)^{\frac1q}}.
\]
The estimate of $\mathcal I$ follows from
\cite[Section 4]{WHLY}. For completeness, we give
the main steps of the argument.

\smallskip
For $s_-=2s-t\ge S_0$, define
\[
Q_{s,t}=\mathbb E^{s_-}\int_s^t
[b(r,B_r+\mathbb E^{s_-}\varphi_r)
-b(r,B_r+\mathbb E^{s_-}\varphi_r^n)]dr.
\]
By conditioning at $s_-$, the mean-value inequality,
\eqref{2.3} and H\"older's inequality, we have
\[
\begin{split}
\|Q_{s,t}\|_{L^p(\Omega;\mathbb R^d)}
&\le C\int_s^t
\|b(r,\cdot)\|_{\mathcal C_b^\alpha
(\mathbb R^d;\mathbb R^d)}
(r-s_-)^{\frac{\alpha-1}{2}}
\|\mathbb E^{s_-}e_r\|_{L^p(\Omega;\mathbb R^d)}dr\\
&\le Cw(s_-,t)^{\frac1q}
(t-s)^{\frac{1+\alpha}{2}-\frac1q}
\sup_{r\in U}\|e_r\|_{L^p(\Omega;\mathbb R^d)}.
\end{split}
\]

\smallskip
To estimate the conditional defect, let $u=(s+t)/2$
and set
\[
c=
\begin{cases}
2s-u, & r\in[s,u),\\
s, & r\in[u,t].
\end{cases}
\]
By conditioning first at $c$ and then using the
tower property of conditional expectations, we obtain
\[
\begin{split}
\mathbb E^{s_-}\delta Q_{s,u,t}
&=\mathbb E^{s_-}\int_s^t
\big[P_{r-c}b(r,\cdot)
(B_c+\mathbb E^{s_-}\varphi_r)-P_{r-c}b(r,\cdot)
(B_c+\mathbb E^{s_-}\varphi_r^n)\\
&\quad-P_{r-c}b(r,\cdot)
(B_c+\mathbb E^c\varphi_r)+P_{r-c}b(r,\cdot)
(B_c+\mathbb E^c\varphi_r^n)\big]dr.
\end{split}
\]
Recall that, for a twice differentiable function
$f:\mathbb R^d\to\mathbb R^d$ with bounded first
and second derivatives, the Newton--Leibniz formula yields
\[
\begin{split}
&|f(x_1)-f(x_2)-f(x_3)+f(x_4)|\\
&\le
\|\nabla f\|_\infty|x_1-x_2-x_3+x_4|+
\|\nabla^2f\|_\infty|x_1-x_2|
\big(|x_1-x_3|+|x_2-x_4|\big).
\end{split}
\]
Applying this inequality to $P_{r-c}b(r,\cdot)$
and using \eqref{2.3}, together with
\[
\|\mathbb E^{s_-}e_r-\mathbb E^ce_r
\|_{L^p(\Omega;\mathbb R^d)}
\le 2w(s_-,r)^{\frac1q}[e]_{w;U,p}
\]
and, by \eqref{2.12},
\[
\mathbb E^{s_-}
|\mathbb E^{s_-}g_r-\mathbb E^cg_r|
\le Cw(s_-,r)^{\frac1q}
(r-s_-)^{1+\frac\alpha2-\frac1q},
\qquad g\in\{\varphi,\varphi^n\},
\]
we obtain
\[
\begin{split}
\|\mathbb E^{s_-}\delta Q_{s,u,t}
\|_{L^p(\Omega;\mathbb R^d)}
&\le Cw(s_-,t)^{\frac2q}
\bigg[(t-s)^{\frac{1+\alpha}{2}-\frac1q}
[e]_{w;U,p}
+(t-s)^{1+\alpha-\frac2q}
\sup_{r\in U}\|e_r\|_{L^p(\Omega;\mathbb R^d)}
\bigg]\\
&\le Cw(s_-,t)^{\frac2q}
(t-s)^{\frac{1+\alpha}{2}-\frac1q}
\left([e]_{w;U,p}
+\sup_{r\in U}\|e_r\|_{L^p(\Omega;\mathbb R^d)}
\right),
\end{split}
\]
where we have used
$(1+\alpha)/2-1/q>0$ and
$(t-s)/2\le r-c\le t-s$.

\smallskip
Moreover, by the spatial H\"older continuity of $b$,
Brownian moment estimates and \eqref{2.12},
\[
\begin{split}
\|\mathcal I_t-\mathcal I_s-Q_{s,t}
\|_{L^1(\Omega;\mathbb R^d)}
\le C(t-s)^{\frac\alpha2}
\int_s^t
\|b(r,\cdot)\|_{\mathcal C_b^\alpha
(\mathbb R^d;\mathbb R^d)}dr.
\end{split}
\]
Summing over uniform partitions, omitting the first
subinterval, yields the required convergence in
$L^1(\Omega;\mathbb R^d)$.

\smallskip
Applying \eqref{3.2} and using
\[
\sup_{r\in U}\|e_r\|_{L^p(\Omega;\mathbb R^d)}
\le \|e_{S_0}\|_{L^p(\Omega;\mathbb R^d)}
+w(S_0,T_0)^{\frac1q}[e]_{w;U,p},
\]
we conclude that
\begin{equation}\label{3.3}
\begin{split}
\|\mathcal I_t-\mathcal I_s\|_{L^p(\Omega;\mathbb R^d)}
\le Cw(s,t)^{\frac1q}
(t-s)^{\frac{1+\alpha}{2}-\frac1q}
\big(\|e_{S_0}\|_{L^p(\Omega;\mathbb R^d)}
+[e]_{w;U,p}\big),
\end{split}
\end{equation}
for every $S_0\le s<t\le T_0$.

\medskip
\textbf{Step 2: Estimate of $\mathcal K$.}
We define
\[
Q_{s,t}=\mathbb E^{s_-}\int_s^t
[b(r,B_r+\mathbb E^{s_-}\varphi_{\kappa_n(r)}^n)
-b(r,B_{\kappa_n(r)}
+\mathbb E^{s_-}\varphi_{\kappa_n(r)}^n)]dr.
\]
For $t-s\le 2h$, the spatial H\"older continuity
of $b$ and Brownian moment estimates give
\[
\|Q_{s,t}\|_{L^p(\Omega;\mathbb R^d)}
\le Cw(s_-,t)^{\frac1q}
h^{\frac\alpha2}(t-s)^{1-\frac1q}.
\]
For $t-s>2h$, we have
$\kappa_n(r)-s_-\ge(t-s)/2$ for $r\in[s,t]$.
Conditioning at $s_-$ and using the time derivative
estimate in \eqref{2.3}, we obtain
\[
\begin{split}
\|Q_{s,t}\|_{L^p(\Omega;\mathbb R^d)}
\le C\int_s^t
\|b(r,\cdot)\|_{\mathcal C_b^\alpha
(\mathbb R^d;\mathbb R^d)}
\int_{\kappa_n(r)-s_-}^{r-s_-}
v^{\frac{\alpha-2}{2}}dvdr\le Cw(s_-,t)^{\frac1q}
h(t-s)^{\frac\alpha2-\frac1q}.
\end{split}
\]
Combining these two cases yields
\[
\|Q_{s,t}\|_{L^p(\Omega;\mathbb R^d)}
\le Cw(s_-,t)^{\frac1q}
(t-s)^\eta h^{1+\frac\alpha2-\frac1q-\eta},
\]
for every $\eta\in(0,(1+\alpha)/2-1/q]$.

\smallskip
For the conditional defect, we use the same
conditioning times as in Step~1. By \eqref{2.12},
\[
\begin{split}
\mathbb E^{s_-}
|\mathbb E^{s_-}\varphi_{\kappa_n(r)}^n
-\mathbb E^c\varphi_{\kappa_n(r)}^n|\le Cw(s_-,t)^{\frac1q}
(t-s)^{1+\frac\alpha2-\frac1q},
\end{split}
\]
where the left-hand side vanishes whenever
$\kappa_n(r)\le s_-$.

\smallskip
If $t-s\ge4h$, then
$\kappa_n(r)-c\ge(t-s)/4$.
Conditioning at $c$, the corresponding integrand
in the conditional defect becomes a spatial
difference of
$(P_{r-c}-P_{\kappa_n(r)-c})b(r,\cdot)$.
By \eqref{2.3},
\[
\begin{split}
\|\nabla(P_{r-c}-P_{\kappa_n(r)-c})
b(r,\cdot)\|_\infty
\le C\|b(r,\cdot)\|_{\mathcal C_b^\alpha
(\mathbb R^d;\mathbb R^d)}
h(t-s)^{\frac{\alpha-3}{2}}.
\end{split}
\]
Consequently,
\[
\|\mathbb E^{s_-}\delta Q_{s,u,t}
\|_{L^p(\Omega;\mathbb R^d)}
\le Cw(s_-,t)^{\frac2q}
h(t-s)^{\frac12+\alpha-\frac2q}.
\]

\smallskip
If $t-s<4h$, we use the fact that
$\varphi_{t_k}^n$ is $\mathcal F_{t_{k-1}}$-measurable
for $k\ge1$. The corresponding integrand vanishes
when $k=0$ or $t_{k-1}\le s_-$. Otherwise,
conditioning at $t_{k-1}$ reduces the estimate to
a spatial difference of
$(P_{r-t_{k-1}}-P_h)b(r,\cdot)$.
Since $r-t_{k-1}\ge h$, by \eqref{2.3},
\[
\|\nabla(P_{r-t_{k-1}}-P_h)b(r,\cdot)\|_\infty
\le C\|b(r,\cdot)\|_{\mathcal C_b^\alpha
(\mathbb R^d;\mathbb R^d)}
h^{\frac{\alpha-1}{2}}.
\]
Thus,
\[
\|\mathbb E^{s_-}\delta Q_{s,u,t}
\|_{L^p(\Omega;\mathbb R^d)}
\le Cw(s_-,t)^{\frac2q}
h^{\frac{\alpha-1}{2}}
(t-s)^{2+\frac\alpha2-\frac2q}.
\]
Combining the above two estimates and using
$\alpha/2-1/q<0$ and $3/2-1/q>0$, we obtain
\[
\begin{split}
\|\mathbb E^{s_-}\delta Q_{s,u,t}
\|_{L^p(\Omega;\mathbb R^d)}
\le Cw(s_-,t)^{\frac2q}
(t-s)^{\frac{1+\alpha}{2}-\frac1q}
h^{1+\frac\alpha2-\frac1q}.
\end{split}
\]

For fixed $n$, the conditioning time eventually
exceeds $\kappa_n(r)$ for almost every $r$
as the partition size tends to zero.
Thus, by Brownian continuity, spatial H\"older
continuity of $b$ and dominated convergence,
the Riemann sums of $Q$, omitting the first
subinterval, converge in $L^1(\Omega;\mathbb R^d)$
to $\mathcal K_t-\mathcal K_s$.

\smallskip
Applying \eqref{3.2}, we conclude that
\begin{equation}\label{3.4}
\|\mathcal K_t-\mathcal K_s\|_{L^p(\Omega;\mathbb R^d)}
\le Cw(s,t)^{\frac1q}
(t-s)^\eta h^{1+\frac\alpha2-\frac1q-\eta},
\end{equation}
for every $0\le s<t\le T$ and
$\eta\in(0,(1+\alpha)/2-1/q]$.

\medskip
\textbf{Step 3: Estimate of $X-X^n$.}
Choose
\[
0<\eta<
\min\left\{
\tfrac{1+\alpha}{2}-\tfrac1q,\,
\tfrac1q-\tfrac12
\right\}.
\]
Combining \eqref{3.1}, \eqref{2.1}, \eqref{3.3}
and \eqref{3.4}, we obtain
\[
\begin{split}
\|e_t-e_s\|_{L^p(\Omega;\mathbb R^d)}\le Cw(s,t)^{\frac1q}
(t-s)^{\frac{1+\alpha}{2}-\frac1q}
\big(\|e_{S_0}\|_{L^p(\Omega;\mathbb R^d)}
+[e]_{w;U,p}\big)+Ch^{\frac{3+\alpha}{2}-\frac2q}
w(s,t)^{\frac1q},
\end{split}
\]
where we have used
$1+\alpha/2-1/q-\eta>(3+\alpha)/2-2/q$.

\smallskip
Note that $[e]_{w;U,p}<\infty$, since
\[
\begin{split}
|e_t-e_s|\le 2\int_s^t
\|b(r,\cdot)\|_{\mathcal C_b^\alpha
(\mathbb R^d;\mathbb R^d)}dr\le 2w(s,t)^{\frac1q}(t-s)^{1-\frac1q}.
\end{split}
\]
Consequently,
\begin{equation}\label{3.5}
\begin{split}
[e]_{w;U,p}\le C(T_0-S_0)^{\frac{1+\alpha}{2}-\frac1q}
\big(\|e_{S_0}\|_{L^p(\Omega;\mathbb R^d)}
+[e]_{w;U,p}\big)+Ch^{\frac{3+\alpha}{2}-\frac2q}.
\end{split}
\end{equation}

\smallskip
Choose a deterministic partition
$0=\tau_0<\cdots<\tau_N=T$, independent of $n$,
such that
\[
C(\tau_{j+1}-\tau_j)^{\frac{1+\alpha}{2}-\frac1q}
\le\tfrac12,\qquad j=0,\ldots,N-1.
\]
Applying \eqref{3.5} on each subinterval gives
\[
[e]_{w;[\tau_j,\tau_{j+1}],p}
\le C\big(
\|e_{\tau_j}\|_{L^p(\Omega;\mathbb R^d)}
+h^{\frac{3+\alpha}{2}-\frac2q}\big).
\]
Moreover,
\[
\begin{split}
\sup_{\tau_j\le t\le\tau_{j+1}}
\|e_t\|_{L^p(\Omega;\mathbb R^d)}
\le\|e_{\tau_j}\|_{L^p(\Omega;\mathbb R^d)}+w(\tau_j,\tau_{j+1})^{\frac1q}
[e]_{w;[\tau_j,\tau_{j+1}],p}.
\end{split}
\]
Since $e_0=0$ and $N$ is independent of $n$,
iterating the above two inequalities yields
\[
\sup_{t\in[0,T]}\|e_t\|_{L^p(\Omega;\mathbb R^d)}
+\max_{0\le j\le N-1}
[e]_{w;[\tau_j,\tau_{j+1}],p}
\le Ch^{\frac{3+\alpha}{2}-\frac2q}.
\]
Splitting the increments of $e$ at the partition
points and using the superadditivity of $w$, we obtain
\begin{equation}\label{3.6}
\sup_{t\in[0,T]}\|e_t\|_{L^p(\Omega;\mathbb R^d)}
+[e]_{w;[0,T],p}
\le Ch^{\frac{3+\alpha}{2}-\frac2q}.
\end{equation}

\smallskip
Taking $U=[0,T]$ in \eqref{3.3} and using
\eqref{3.6} with $p$ replaced by $m$, we have,
for every $m\in[2,\infty)$,
\[
\|\mathcal I_t-\mathcal I_s\|_{L^m(\Omega;\mathbb R^d)}
\le Ch^{\frac{3+\alpha}{2}-\frac2q}
w(s,t)^{\frac1q}(t-s)^{\frac{1+\alpha}{2}-\frac1q}.
\]
For $\gamma\in[0,(1+\alpha)/2-1/q)$, we now choose
\[
\gamma<\eta<
\min\left\{
\tfrac{1+\alpha}{2}-\tfrac1q,\,
\gamma+\tfrac1q-\tfrac12
\right\}.
\]
It follows from \eqref{3.4} that
\[
\begin{split}
\|\mathcal K_t-\mathcal K_s\|_{L^m(\Omega;\mathbb R^d)}
\le Ch^{1+\frac\alpha2-\frac1q-\eta}
w(s,t)^{\frac1q}(t-s)^\eta\le Ch^{\frac{3+\alpha}{2}-\frac2q-\gamma}
w(s,t)^{\frac1q}(t-s)^\eta.
\end{split}
\]
Consequently,
\[
\begin{split}
\|\mathcal I_t-\mathcal I_s\|_{L^m(\Omega;\mathbb R^d)}
+\|\mathcal K_t-\mathcal K_s\|_{L^m(\Omega;\mathbb R^d)}\le
Ch^{\frac{3+\alpha}{2}-\frac2q-\gamma}
w(s,t)^{\frac1q}(t-s)^\eta.
\end{split}
\]
Taking $m\ge p$ sufficiently large such that
$\eta-\gamma>1/m$ and applying the weighted
Kolmogorov--Chentsov theorem
\cite[Lemma 2.6]{WHLY}, we obtain, for $\gamma>0$,
\[
\begin{split}
\|\mathcal I\|_{L^p(\Omega;
\mathcal C_{[0,T]}^{\gamma,w^{1/q}}(\mathbb R^d))}
+\|\mathcal K\|_{L^p(\Omega;
\mathcal C_{[0,T]}^{\gamma,w^{1/q}}(\mathbb R^d))}\le Ch^{\frac{3+\alpha}{2}-\frac2q-\gamma},
\end{split}
\]
where we have used $\mathcal I_0=\mathcal K_0=0$.
For $\gamma=0$, the same estimate follows by applying
the weighted Kolmogorov--Chentsov theorem with a
positive exponent smaller than $\eta-1/m$ to the
increment estimate for $\gamma=0$, as in the proof
of Lemma~\ref{lem2.1}.

\smallskip
Combining the above estimate with \eqref{3.1}
and \eqref{2.2}, we obtain
\[
\|X-X^n\|_{L^p(\Omega;
\mathcal C_{[0,T]}^{\gamma,w^{1/q}}(\mathbb R^d))}
\le Ch^{\frac{3+\alpha}{2}-\frac2q-\gamma}.
\]
Since $h=T/n$, we prove \eqref{1.4}.
Taking $\gamma=0$ and dropping the weighted
seminorm yields \eqref{1.5}.
\hfill$\square$

\bigskip\noindent
\textbf{Acknowledgements}

\medskip\noindent
Guangying Lv was partially supported by the National Natural Science Foundation of China grant 12171247. Junhao Hu was partially supported by the National Natural Science Foundation of China grant 62373383 and the Fundamental Research Funds for the Central Universities of South-Central Minzu University grants KTZ20051 and CZT20020.

\bigskip\noindent
\textbf{Conflicts of Interest}

\medskip\noindent
The authors declare that they have no competing interests.


\begin{thebibliography}{00}\label{ref:ref}\addtolength{\itemsep}{-1.0ex}
\bibitem{BHY} J.~Bao, X.~Huang and C.~Yuan,
Convergence rate of Euler--Maruyama scheme for SDEs
with H\"older--Dini continuous drifts,
J. Theoret. Probab. \textbf{32}(2) (2019) 848--871.

\bibitem{BDG1} O.~Butkovsky, K.~Dareiotis and M.~Gerencs\'er,
Approximation of SDEs: A stochastic sewing approach,
Probab. Theory Relat. Fields \textbf{181} (2021) 975--1034.

\bibitem{DG} K.~Dareiotis and M.~Gerencs\'er,
On the regularisation of the noise for the
Euler--Maruyama scheme with irregular drift,
Electron. J. Probab. \textbf{25} (2020) 1--18.

\bibitem{DGL} K.~Dareiotis, M.~Gerencs\'er and K.~L\^e,
Quantifying a convergence theorem of Gy\"ongy and Krylov,
Ann. Appl. Probab. \textbf{33}(3) (2023) 2291--2323.

\bibitem{GG} L.~Galeati and M.~Gerencs\'er,
Solution theory of fractional SDEs in complete
subcritical regimes,
Forum Math. Sigma \textbf{13} (2025) e12, 1--66.

\bibitem{JS} B.~Jourdain and S.~Menozzi,
Convergence rate of the Euler--Maruyama scheme
applied to diffusion processes with
$L^q$-$L^\rho$ drift coefficient and additive noise,
Ann. Appl. Probab. \textbf{34}(1B) (2024) 1663--1697.

\bibitem{Le20} K.~L\^e,
A stochastic sewing lemma and applications,
Electron. J. Probab. \textbf{25}(38) (2020) 1--55.

\bibitem{LL} K.~L\^e and C.~Ling,
Taming singular stochastic differential equations:
A numerical method,
Ann. Probab. \textbf{53}(5) (2025) 1764--1824.

\bibitem{LS} G.~Leobacher and M.~Sz\"olgyenyi,
A strong order $1/2$ method for multidimensional
SDEs with discontinuous drift,
Ann. Appl. Probab. \textbf{27}(4) (2017) 2383--2418.

\bibitem{Pamen} O.~Menoukeu Pamen and D.~Taguchi,
Strong rate of convergence for the Euler--Maruyama
approximation of SDEs with H\"older continuous
drift coefficient,
Stochastic Process. Appl. \textbf{127}(8) (2017) 2542--2559.

\bibitem{MY} T.~M\"uller-Gronbach and L.~Yaroslavtseva,
On the performance of the Euler--Maruyama scheme
for SDEs with discontinuous drift coefficient,
Ann. Inst. Henri Poincar\'e Probab. Stat.
\textbf{56}(2) (2020) 1162--1178.

\bibitem{NS} A.~Neuenkirch and M.~Sz\"olgyenyi,
The Euler--Maruyama scheme for SDEs with irregular
drift: convergence rates via reduction to a
quadrature problem,
IMA J. Numer. Anal. \textbf{41}(2) (2021) 1164--1196.

\bibitem{NT1} H.L.~Ngo and D.~Taguchi,
Strong rate of convergence for the Euler--Maruyama
approximation of stochastic differential equations
with irregular coefficients,
Math. Comp. \textbf{85} (2016) 1793--1819.

\bibitem{NT} H.L.~Ngo and D.~Taguchi,
Strong convergence for the Euler--Maruyama
approximation of stochastic differential equations
with discontinuous coefficients,
Statist. Probab. Lett. \textbf{125} (2017) 55--63.

\bibitem{WHLY} J.~Wei, J.~Hu, G.~Lv and C.~Yuan,
The Euler--Maruyama scheme for SDEs with
low-regularity drift and additive noise,
IMA J. Numer. Anal. (2026),
doi:10.1093/imanum/drag172.

\bibitem{WHY} J.~Wei, J.~Hu and C.~Yuan,
Stochastic differential equations with low
regularity growing drift and applications,
SIAM J. Math. Anal. \textbf{57}(5) (2025) 4867--4907.
\end{thebibliography}
\end{document}